\documentclass[11pt,a4paper]{article}
\usepackage[T1]{fontenc}
\usepackage[utf8]{inputenc}
\usepackage{lmodern}
\usepackage{amsmath,amssymb,amsthm,mathtools}
\usepackage{microtype}
\usepackage{geometry}
\usepackage{array,booktabs,graphicx}
\usepackage{tikz}
\usepackage{hyperref}
\hypersetup{hidelinks,pdfauthor={Xiaolei Lu and Yong-De Feng},pdftitle={On strong edge-coloring of graphs with maximum degree 6}}
\newtheorem{conjecture}{Conjecture}[section]
\newtheorem{theorem}[conjecture]{Theorem}
\newtheorem{lemma}[conjecture]{Lemma}
\newtheorem{claim}[conjecture]{Claim}
\newcommand{\mad}{\operatorname{mad}}
\newcommand{\cs}{\chi'_s}

\title{On strong edge-coloring of graphs with maximum degree 6}
\author{Xiaolei Lu \quad Yong-De Feng\thanks{Corresponding author. E-mail: \texttt{ydfengxj@163.com}}\\[3pt]
{\small College of Mathematics and Systems Science, Xinjiang University, Urumqi, Xinjiang 830017, China}}
\date{}
\begin{document}
\maketitle
\vspace{-1.0cm}
\begin{abstract}
A strong edge-coloring of a graph is an edge-coloring in which every color class is an induced matching. We prove that every graph $G$ with maximum degree at most six and maximum average degree less than $26/5$ has strong chromatic index at most $45$. For maximum degree six, this is the bound predicted by the Erd\H{o}s--Ne\v{s}et\v{r}il conjecture. The proof combines local coloring extensions with discharging. An eleven-edge extension is established by an explicit nonzero coefficient in a conflict polynomial, while Hall-deficient color lists yield the neighborhood restrictions needed to control the charge received by vertices of degree four.
\end{abstract}
\noindent\textbf{Keywords:} Strong edge-coloring; strong chromatic index; maximum average degree; discharging.
\par\noindent\textbf{2020 Mathematics Subject Classification:} 05C15.

\section{Introduction}
All graphs are finite, simple, and undirected. A \emph{strong edge-coloring} assigns different colors to any two distinct edges that share an endpoint or have adjacent endpoints. Equivalently, each color class is an induced matching, or the coloring is a proper vertex-coloring of the square of the line graph. The least number of colors is the \emph{strong chromatic index}, denoted by $\cs(G)$.

For a vertex $v$, write $N(v)$ and $d(v)$ for its neighborhood and degree; $\Delta(G)$ and $\delta(G)$ denote the maximum and minimum degrees. A $k$-vertex has degree $k$, and the superscripts $k^-$ and $k^+$ indicate degree at most and at least $k$, respectively. We write $G-U$ for the graph obtained by deleting a vertex set $U$. The maximum average degree is
\[
\mad(G)=\max_{\substack{F\subseteq G\\ |V(F)|>0}}\frac{2|E(F)|}{|V(F)|}.
\]
This parameter bounds the density of every subgraph and is therefore suited to minimal-counterexample and discharging arguments.

Strong edge-coloring was introduced by Fouquet and Jolivet~\cite{FouquetJolivet}. The central conjecture, posed by Erd\H{o}s and Ne\v{s}et\v{r}il, predicts the following bound.
\begin{conjecture}[\cite{Erdos1988}]\label{conj:EN}
For any graph $G$ with maximum degree $\Delta(G)$,
\[
\cs(G)\le
\begin{cases}
\frac54\Delta(G)^2,&\text{if $\Delta(G)$ is even},\\[2pt]
\frac54\Delta(G)^2-\frac12\Delta(G)+\frac14,&\text{if $\Delta(G)$ is odd}.
\end{cases}
\]
\end{conjecture}
For sufficiently large $\Delta(G)$, Molloy and Reed~\cite{MolloyReed} used probabilistic methods to prove $\cs(G)\le 1.998\Delta(G)^2$; Bruhn and Joos~\cite{BruhnJoos} improved this to $1.93\Delta(G)^2$, and Hurley, de Joannis de Verclos and Kang~\cite{Hurley} further refined it to $1.772\Delta(G)^2$.

For $\Delta(G)\le3$, Andersen~\cite{Andersen} and independently Hor\'ak, Qing, and Trotter~\cite{Horak} verified Conjecture~\ref{conj:EN}. For $\Delta(G)=4$, the conjectured bound is $20$; Cranston~\cite{Cranston} showed $22$ colors suffice, with Huang, Santana and Yu~\cite{Huang} improving this to $21$. Lv, Li and Yu~\cite{LvLiYu} proved that $\cs(G)\le20$ if $\Delta(G)\le4$ and $\mad(G)<51/13$. For $\Delta(G)=5$, Zang~\cite{Zang} established $\cs(G)\le37$ (conjectured $29$); Lu, Liu and Hu~\cite{LuLiuHu} confirmed the conjectured $29$ holds when $\mad(G)<22/5$. For a survey of strong edge-coloring, see~\cite{Survey}.

Maximum-average-degree hypotheses have also proved effective for strong edge-coloring of subcubic graphs~\cite{Hocquard} and for sparse graphs with larger maximum degree~\cite{Choi}. The results of Lv, Li and Yu~\cite{LvLiYu} and Lu, Liu and Hu~\cite{LuLiuHu} attain the conjectured bounds at degrees four and five under such hypotheses. For graphs of maximum degree at most six without a sparsity restriction, Wang recently obtained an upper bound of $57$~\cite{Wang}. We establish the conjectured $45$-color bound at degree six when the maximum average degree is less than $26/5$.
\begin{theorem}\label{thm:main}
For a graph $G$ with $\Delta(G)\le6$ and $\mad(G)<26/5$, $\cs(G)\le45$.
\end{theorem}
The main difficulty in the discharging step is that a $6$-vertex may have to support several $4$-neighbors. We control this sharing in two ways: a double-star reduction isolates the neighbors of an adjacent pair of $4$-vertices, and Hall-deficient lists identify the neighbors that can supply enough charge in the remaining cases. A separate eleven-edge extension limits the number of $5$-neighbors that demand the largest transfer.

\section{Proof of Theorem~\ref{thm:main}}
To prove Theorem~\ref{thm:main}, we need two lemmas on systems of distinct representatives and polynomials. Let $S_1,\ldots,S_n$ be $n$ subsets of $S$; a \emph{system of distinct representatives} (SDR) for them is a set $\{s_1,\ldots,s_n\}\subseteq S$ where $s_i\in S_i$ and $s_i\ne s_j$ for $i\ne j$.
\begin{lemma}[Hall's marriage theorem~\cite{Hall}]\label{lem:hall}
The sets $S_1,\ldots,S_n$ have an SDR if and only if $|\bigcup_{i\in I} S_i|\ge |I|$ for every $I\subseteq\{1,\ldots,n\}$.
\end{lemma}
For a polynomial $P=P(x_1,\ldots,x_n)$, let $\deg(P)$ denote its degree and $[x_1^{k_1}\cdots x_n^{k_n}]P$ the coefficient of the indicated monomial.
\begin{lemma}[Combinatorial Nullstellensatz~\cite{Alon}]\label{lem:CN}
Let $F$ be a field and $P\in F[x_1,\ldots,x_n]$. Suppose $\deg P=\sum_{i=1}^n k_i$, where $k_i\ge0$, and $[x_1^{k_1}\cdots x_n^{k_n}]P\ne0$. For any sets $S_i\subseteq F$ with $|S_i|>k_i$, there exist $s_i\in S_i$ such that $P(s_1,\ldots,s_n)\ne0$.
\end{lemma}
Suppose that Theorem~\ref{thm:main} is false and choose a counterexample $H$ with the fewest vertices. Then $H$ is connected, $\Delta(H)\le6$, $\mad(H)<26/5$, and every graph $H-U$ with $U\ne\varnothing$ has a strong $45$-edge-coloring. A strong coloring of $H-U$ is a partial strong coloring of $H$: if two retained edges have adjacent endpoints in $H$, the joining edge also lies in the induced subgraph $H-U$. Erasing selected colors preserves this property.

For a partial coloring $\psi$ and an uncolored edge $e$, let $L_\psi(e)$ be the subset of $\{1,\ldots,45\}$ not used on colored edges that strongly conflict with $e$ in the original graph $H$. We abbreviate this to $L(e)$. All degrees below are degrees in $H$.

We use the following conflict-count estimate repeatedly. When $x$ is deleted and $xy$ is an uncolored edge of $H$, every already colored edge strongly conflicting with $xy$ lies either at a neighbor of $y$ other than $x$, or at a neighbor of $x$ other than $y$. Consequently,
\begin{equation}\label{eq:count}
|L(xy)|\ge45-\left[\sum_{z\in N(y)\setminus\{x\}}d(z)+\sum_{z\in N(x)\setminus\{y\}}(d(z)-1)\right].
\end{equation}
This upper count may include uncolored or repeated edges, which only strengthens the resulting lower bound for $|L(xy)|$. After further colors are erased, we count only the edges that remain colored.

\begin{claim}\label{cl:greedy}
Let $\psi$ be a partial strong $45$-edge-coloring of $H$, and let its uncolored edges be $e_1,\ldots,e_k$. If $|L_\psi(e_i)|\ge i$ for $1\le i\le k$, then $\psi$ extends to a strong $45$-edge-coloring of $H$.
\end{claim}
\begin{proof}
Color $e_1,e_2,\ldots,e_k$ in that order. After $e_1,\ldots,e_{i-1}$ have been colored, at most $i-1$ colors have been removed from $L_\psi(e_i)$, so a permissible color remains for $e_i$.
\end{proof}
We next establish the local structural restrictions used in the discharging argument.

\subsection{Reducible configurations}
\begin{claim}\label{cl:mindeg}
$\delta(H)\ge4$.
\end{claim}
\begin{proof}
Suppose that $v$ has degree $r\le3$ and color $H-v$ by minimality. If $r=0$, this already colors $H$. Otherwise, write $N(v)=\{v_1,\ldots,v_r\}$. For each $i$,
\[
|L(vv_i)|\ge45-\left[6(d(v_i)-1)+\sum_{j\ne i}(d(v_j)-1)\right]\ge45-30-5(r-1)\ge5.
\]
There are at most three uncolored edges, so Claim~\ref{cl:greedy} extends the coloring to $H$, a contradiction.
\end{proof}

\begin{claim}\label{cl:44neighbors}
If $v_1$ and $v_2$ are adjacent $4$-vertices, then all vertices in $N(v_1)\setminus\{v_2\}$ and $N(v_2)\setminus\{v_1\}$ are $6$-vertices.
\end{claim}
\begin{proof}
Let $v$ be a $4$-vertex with neighbors $v_1,v_2,v_3,v_4$, where $d(v_1)=4$. Suppose $d(v_2)\le5$. Color $H-v$. The conflict-count estimate gives
\begin{align*}
|L(vv_1)|&\ge45-(18+4+5+5)=13,\\
|L(vv_2)|&\ge45-(24+3+5+5)=8,\\
|L(vv_3)|,\ |L(vv_4)|&\ge45-(30+3+4+5)=3.
\end{align*}
The order $vv_3,vv_4,vv_2,vv_1$ satisfies Claim~\ref{cl:greedy}, a contradiction. Thus every neighbor of $v$ other than $v_1$ has degree six. Applying the same argument with the endpoints interchanged proves the assertion.
\end{proof}

\begin{claim}\label{cl:four}
If a $4$-vertex has only $5^+$-vertices as neighbors, it has at least three $6$-vertices as neighbors.
\end{claim}
\begin{proof}
Suppose that $v$ has two $5$-neighbors $v_3,v_4$, and write its other neighbors as $v_1,v_2$. Color $H-v$. Since $d(v_1),d(v_2)\le6$, the conflict-count estimate gives
\[
|L(vv_1)|,|L(vv_2)|\ge45-(30+5+4+4)=2,
\quad |L(vv_3)|,|L(vv_4)|\ge45-(24+5+5+4)=7.
\]
The order $vv_1,vv_2,vv_3,vv_4$ satisfies Claim~\ref{cl:greedy}, a contradiction.
\end{proof}

\begin{claim}\label{cl:5has6}
Every $5$-vertex in $H$ has at least one $6$-neighbor.
\end{claim}
\begin{proof}
Let $v$ be a $5$-vertex with $N(v)=\{v_1,\ldots,v_5\}$. Suppose $d(v_i)\le5$ for every $i$. By minimality, $H-v$ has a strong $45$-edge-coloring. For each $i$,
\[
|L(vv_i)|\ge45-\left[6(d(v_i)-1)+\sum_{j\ne i}(d(v_j)-1)\right]\ge5.
\]
By Claim~\ref{cl:greedy}, this coloring extends to $H$, a contradiction.
\end{proof}
For a $5$-vertex $w$, let $r(w)$ be its number of $6$-neighbors; the preceding claim gives $1\le r(w)\le5$. We call $w$ \emph{super-bad}, \emph{bad}, \emph{semi-bad}, \emph{semi-good}, or \emph{good} when $r(w)=1,2,3,4$, or $5$, respectively.

\begin{claim}\label{cl:6four}
Each $6$-vertex in $H$ has at most four $4$-neighbors.
\end{claim}
\begin{proof}
Suppose that $N(u)=\{v_1,\ldots,v_6\}$, where $v_1,\ldots,v_5$ have degree four. Write $N(v_1)\setminus\{u\}=\{z_1,z_2,z_3\}$. Color $H-\{u,v_1\}$ strongly with $45$ colors. The nine uncolored edges, listed in their prospective coloring order, are
\[
uv_6,\quad v_1z_1,v_1z_2,v_1z_3,\quad uv_1,uv_2,uv_3,uv_4,uv_5.
\]
Table~\ref{tab:nine} bounds the number of colored edges strongly conflicting with each uncolored edge in $H$.
\begin{table}[htbp]\centering\small
\caption{Colored-conflict bounds for the nine-edge extension in Claim~\ref{cl:6four}.}\label{tab:nine}
\begin{tabular}{@{}lll@{}}\toprule
Uncolored edge & Conflict bound & List lower bound\\\midrule
$uv_6$ & $5\cdot6+4(4-1)=42$ & $3$\\
$v_1z_i$ & $5\cdot6+2(6-1)=40$ & $5$\\
$uv_j$ $(2\le j\le5)$ & $3\cdot6+3(4-1)+(6-1)=32$ & $13$\\
$uv_1$ & $3(6-1)+4(4-1)+(6-1)=32$ & $13$\\\bottomrule
\end{tabular}
\end{table}
In the last row the three edges $v_1z_i$ have no assigned colors; accordingly, each $z_i$ has at most five incident colored edges. These estimates count already colored edges in the original graph. Shared neighbors or repeated counted edges can only decrease the actual number of colored conflicts. Thus the displayed ordering has list sizes at least $(3,5,5,5,13,13,13,13,13)$, meeting the successive-coloring condition of Claim~\ref{cl:greedy}. This contradicts minimality.
\end{proof}

\begin{claim}\label{cl:superbadouter}
Let $w$ be a super-bad $5$-vertex whose unique $6$-neighbor $u$ has at least three $5^-$-neighbors. Then every vertex in $N(w)\setminus\{u\}$ is a semi-good $5$-vertex, and $w$ is its only $5^-$-neighbor.
\end{claim}
\begin{proof}
Write $N(w)=\{u,z_1,z_2,z_3,z_4\}$, so $d(z_i)\le5$. Since $u$ has two other $5^-$-neighbors, the sum of degrees of its remaining five neighbors is at most $2\cdot5+3\cdot6=28$. After coloring $H-w$, the available-color list of $wu$ has size at least
\[
|L(wu)|\ge45-28-4(5-1)=1.
\]
For each $i$, the other four neighbors of $z_i$ contribute at most $4\cdot6$ conflicts, while the four other spokes at $w$ have at most $5+3\cdot4$ potential conflicts. Hence $|L(wz_i)|\ge4$. If $d(z_i)\le4$, the first term drops to $3\cdot6$, so $|L(wz_i)|\ge10$. If $d(z_i)=5$ and has a $5^-$-neighbor besides $w$, its other four neighbors have degree sum at most $3\cdot6+5=23$, so $|L(wz_i)|\ge5$. In either exceptional situation, color $wu$ first, three ordinary outer spokes next, and the exceptional spoke last; the list lower bounds $(1,4,4,4,5)$ allow greedy extension, a contradiction. Hence each $z_i$ is a $5$-vertex whose four neighbors other than $w$ have degree six, as asserted.
\end{proof}

\begin{figure}[htbp]\centering
\begin{tikzpicture}[x=1cm,y=1cm,scale=.85,every node/.style={font=\small}]
\coordinate (x) at (0,0); \coordinate (y) at (2.6,0);
\draw (x)--(y);
\foreach \i/\yy in {1/0.75,2/0,3/-0.75} {\coordinate (a\i) at (-1.35,\yy);\coordinate (b\i) at (3.95,\yy);\draw (a\i)--(x);\draw (y)--(b\i);\fill (a\i) circle (1.7pt);\fill (b\i) circle (1.7pt);\node[left] at (a\i) {$a_{\i}$};\node[right] at (b\i) {$b_{\i}$};}
\fill (x) circle (1.7pt);\fill (y) circle (1.7pt);
\node[above] at (x) {$x$};\node[above] at (y) {$y$};
\node[below] at (x) {$d(x)=4$};\node[below] at (y) {$d(y)=4$};
\end{tikzpicture}
\caption{The double-star neighborhood of a $(4,4)$-edge $xy$. The six exterior vertices have degree six; only edges required in Claim~\ref{cl:doublestar} are shown.}\label{fig:double}
\end{figure}
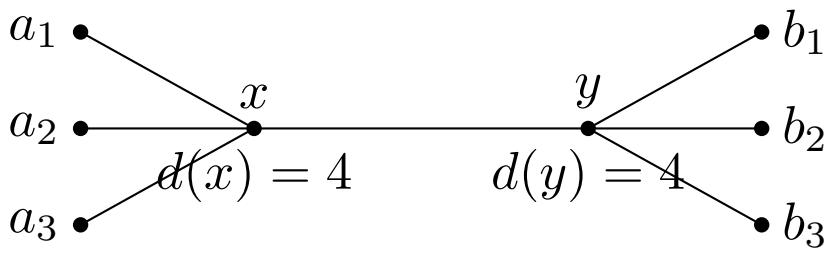

\begin{claim}[Double-star restriction at a $(4,4)$-edge]\label{cl:doublestar}
Let $xy$ join two $4$-vertices, and put $A=N(x)\setminus\{y\}$ and $B=N(y)\setminus\{x\}$. Then $A\cap B=\varnothing$, every vertex in $A\cup B$ has degree six, and each $a\in A$ (respectively, $b\in B$) has $x$ (respectively, $y$) as its only $5^-$-neighbor.
\end{claim}
\begin{proof}
By Claim~\ref{cl:44neighbors}, all vertices in $A\cup B$ have degree six. Write $A=\{a_1,a_2,a_3\}$ and $B=\{b_1,b_2,b_3\}$, without assuming that $A$ and $B$ are disjoint. Color $H-\{x,y\}$ strongly with $45$ colors. For $a\in A$,
\[
|L(xa)|\ge45-\left[\sum_{z\in N(a)\setminus\{x\}}d(z)+\sum_{a'\in A\setminus\{a\}}(d(a')-1)\right]\ge45-30-10=5.
\]
The first sum covers conflicts through $a$, and the second covers those through the other outer neighbors of $x$. All edges at $y$ are uncolored. The same estimate holds for every $yb$ with $b\in B$. Repeated edges in these upper counts do not invalidate the bounds.

Suppose an outer endpoint, say $a\in A$, has a $5^-$-neighbor other than $x$. Then the first sum is at most $29$, so $|L(xa)|\ge6$. This includes the possibility $a\in B$, in which case $y$ is such a neighbor. Each spoke list has at least five colors, and one has at least six. Hence every subfamily of at most five lists has union of size at least its cardinality, while the full family has union of size at least six. Hall's theorem gives six distinct spoke colors. Moreover,
\[
|L(xy)|\ge45-\sum_{a\in A}(d(a)-1)-\sum_{b\in B}(d(b)-1)\ge15,
\]
so at least nine colors remain for $xy$ after the spokes are colored. This extends the coloring, a contradiction. By symmetry no outer endpoint has an additional $5^-$-neighbor, and hence $A\cap B=\varnothing$.
\end{proof}
The local double-star neighborhood is shown in Figure~\ref{fig:double}.

\begin{claim}[Super-bad star degree-sum restriction]\label{cl:degreesum}
If a $6$-vertex $u$ has a super-bad $5$-neighbor $w$, then
\begin{equation}\label{eq:sum25}
\sum_{z\in N(u)\setminus\{w\}}d(z)\ge25.
\end{equation}
\end{claim}
\begin{proof}
Write $N(w)\setminus\{u\}=\{z_1,z_2,z_3,z_4\}$, where each $d(z_i)\le5$. After coloring $H-w$, every outer spoke satisfies
\[
|L(wz_i)|\ge45-[4\cdot6+5+3\cdot4]=4,
\]
and
\[
|L(wu)|\ge45-\sum_{z\in N(u)\setminus\{w\}}d(z)-4\cdot4.
\]
If the sum in~\eqref{eq:sum25} were at most $24$, the list lower bounds in the order $wz_1,wz_2,wz_3,wz_4,wu$ would be $(4,4,4,4,5)$, permitting a sequential extension. This contradiction proves the claim.
\end{proof}

\begin{claim}\label{cl:twoSuperbad}
A $6$-vertex has at most two super-bad $5$-neighbors.
\end{claim}
\begin{proof}
Suppose a $6$-vertex $u$ is adjacent to three super-bad $5$-vertices $w_1,w_2,w_3$. Put $Z=N(w_1)\setminus\{u\}=\{z_1,\ldots,z_4\}$ and $W=N(w_2)\setminus\{u\}=\{t_1,\ldots,t_4\}$. By Claim~\ref{cl:superbadouter}, all vertices in $Z\cup W$ are semi-good $5$-vertices having their respective center as their only $5^-$-neighbor. None of $w_1,w_2,w_3$ belongs to $Z\cup W$, since these three vertices are super-bad whereas every member of $Z\cup W$ is semi-good. It follows that $w_1,w_2$ are nonadjacent, $Z\cap W=\varnothing$, and no edges join $Z$ to $W$: a cross edge between two members of $Z\cup W$ would give each a second $5^-$-neighbor. Moreover, $w_1t_j$ and $w_2z_i$ are impossible, since they would give $t_j$ or $z_i$, respectively, a second $5^-$-neighbor. Thus for any edges $w_1z_i$ and $w_2t_j$, the endpoint sets are disjoint and no joining edge exists. These two outer spokes therefore do not strongly conflict.

Color $H-w_1$ and then erase the colors on $uw_2,uw_3,w_2t_1,w_2t_2,w_2t_3,w_2t_4$. Relabel the eleven uncolored edges in the order
\[
(e_1,\ldots,e_{11})=(w_1z_1,\ldots,w_1z_4,uw_1,uw_3,uw_2,w_2t_1,\ldots,w_2t_4).
\]
The edge indexing in the simultaneous extension is illustrated in Figure~\ref{fig:eleven}.
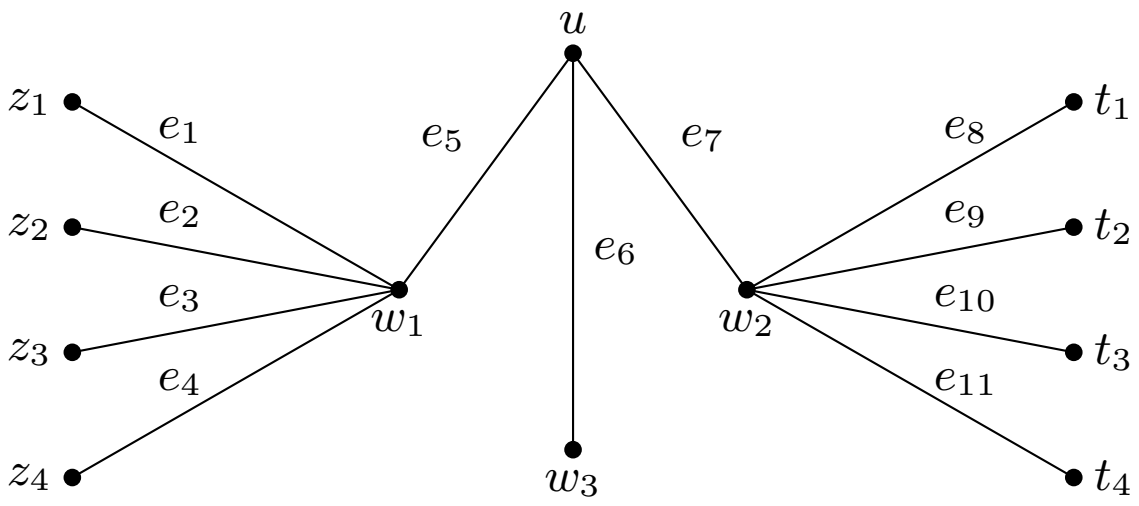
\begin{figure}[htbp]\centering
\begin{tikzpicture}[x=1cm,y=1cm,scale=.92,every node/.style={font=\footnotesize}]
\coordinate (u) at (0,1.7);\coordinate (w1) at (-1.25,0);\coordinate (w2) at (1.25,0);\coordinate (w3) at (0,-1.15);
\foreach \i/\yy in {1/1.35,2/0.45,3/-0.45,4/-1.35} {
\coordinate (z\i) at (-3.6,\yy);\coordinate (t\i) at (3.6,\yy);
\draw (w1)--node[above,pos=.67] {$e_{\i}$} (z\i);
\pgfmathtruncatemacro{\j}{\i+7}\draw (w2)--node[above,pos=.67] {$e_{\j}$} (t\i);
\fill (z\i) circle (1.8pt);\fill (t\i) circle (1.8pt);
\node[left] at (z\i) {$z_{\i}$};\node[right] at (t\i) {$t_{\i}$};}
\draw (u)--node[above left] {$e_5$} (w1);
\draw (u)--node[right] {$e_6$} (w3);
\draw (u)--node[above right] {$e_7$} (w2);
\foreach \n in {u,w1,w2,w3}{\fill (\n) circle (1.8pt);}
\node[above] at (u) {$u$};\node[below] at (w1) {$w_1$};\node[below] at (w2) {$w_2$};\node[below] at (w3) {$w_3$};
\end{tikzpicture}
\caption{The eleven edges $e_1,\ldots,e_{11}$ in Claim~\ref{cl:twoSuperbad}. The selected edges are shown; other edges of $H$ are omitted.}\label{fig:eleven}
\end{figure}

\begin{table}[htbp]\centering\small
\caption{Colored-conflict bounds for the eleven-edge extension.}\label{tab:eleven}
\begin{tabular}{@{}lll@{}}\toprule
Uncolored edges & Conflict bound & List lower bound\\\midrule
$w_1z_i,\ w_2t_j$ & $4\cdot6+3\cdot4+3=39$ & $6$\\
$uw_1,\ uw_2$ & $4\cdot4+4+3\cdot6=38$ & $7$\\
$uw_3$ & $4\cdot5+3\cdot6=38$ & $7$\\\bottomrule
\end{tabular}
\end{table}
Table~\ref{tab:eleven} bounds the number of colored strong conflicts in the original graph. The first row counts edges incident with the four degree-six neighbors of an outer endpoint, edges at the other three outer endpoints of that star, and the three remaining colored edges incident with $u$. In the second row the four outer endpoints of the center are degree-five vertices and the four colored edges incident with $w_3$ are counted separately. Since $w_3$ is super-bad, its four other neighbors have degree at most five, proving the last row. Every possible colored strong conflict is contained in these categories; overlaps can only improve the lower bounds.

Each set $\{e_1,\ldots,e_7\}$ and $\{e_5,\ldots,e_{11}\}$ is a clique in the strong-conflict graph: spokes at the same center meet, the three edges at $u$ meet, and each edge at $u$ conflicts with every outer spoke through $uw_1$ or $uw_2$. Together with the cross-conflict exclusions above, this shows that the strong-conflict graph is the union of the seven-cliques on $e_1,\ldots,e_7$ and $e_5,\ldots,e_{11}$, which share $e_5,e_6,e_7$. For $m\ge1$, define the Vandermonde polynomial
\[
D_m(y_1,\ldots,y_m)=\prod_{1\le i<j\le m}(y_i-y_j)=\det(y_i^{m-j})_{i,j=1}^m.
\]
Associate the variable $x_i$ with the color assigned to $e_i$. Taking one factor $x_i-x_j$ for each conflicting pair, always with $i<j$, gives
\begin{equation}\label{eq:poly}
P(x_1,\ldots,x_{11})=D_7(x_1,\ldots,x_7)\left(\prod_{i=5}^7\prod_{j=8}^{11}(x_i-x_j)\right)D_4(x_8,\ldots,x_{11}).
\end{equation}
The first Vandermonde accounts for pairs in $\{1,\ldots,7\}$, the mixed product for $5\le i\le7<j\le11$, and the last Vandermonde for pairs in $\{8,\ldots,11\}$. These sets of pairs are disjoint and exhaust the conflicts. Thus $\deg P=\binom72+3\cdot4+\binom42=39$. Put $\alpha=(5,4,3,2,5,0,6,5,4,3,2)$. We prove directly that
\begin{equation}\label{eq:coeff}
[x_1^{\alpha_1}\cdots x_{11}^{\alpha_{11}}]P=1.
\end{equation}
Every monomial in $D_m$ has exponent vector a permutation of $(m-1,\ldots,0)$, with the corresponding determinant sign. The exponents of $x_1,\ldots,x_4$ force the first Vandermonde to use $(5,4,3,2)$ there; its remaining exponents on $(x_5,x_6,x_7)$ must be a permutation of $(6,1,0)$. Since the target exponent of $x_6$ is zero, its Vandermonde exponent is zero and all four factors $(x_6-x_j)$ select $-x_j$. The target exponent of $x_5$ is five, while its four mixed factors can supply at most four powers, so its Vandermonde exponent must be one. The first Vandermonde therefore contributes $(5,4,3,2,1,0,6)$ with coefficient $+1$: this vector is obtained from $(6,5,4,3,2,1,0)$ by moving the first entry past six positions.

All four $(x_5-x_j)$ factors select $x_5$, and all four $(x_7-x_j)$ select $-x_j$. Thus the mixed factor contributes $x_5^4\prod_{j=8}^{11}x_j^2$ and has sign $(-1)^8=1$. The last Vandermonde contributes the remaining exponents $(3,2,1,0)$ with coefficient $+1$. Each selection is forced; hence the coefficient is one.

The eleven exponents in $\alpha$ sum to $39$ and are strictly smaller, coordinate by coordinate, than the guaranteed list sizes $(6,6,6,6,7,7,7,6,6,6,6)$ in Table~\ref{tab:eleven}. Viewing the colors $1,\ldots,45$ as distinct elements of $\mathbb Q$, Combinatorial Nullstellensatz (Lemma~\ref{lem:CN}) therefore gives colors $c_i\in L(e_i)$ such that $P(c_1,\ldots,c_{11})\ne0$. Each factor of $P$ enforces distinct colors on a pair of strongly conflicting uncolored edges; the outer four-edge stars have no mutual conflicts, as proved above. Thus $P(c_1,\ldots,c_{11})\ne0$ gives a valid simultaneous extension to all eleven edges, a contradiction.
\end{proof}

\subsection{Discharging}
Assign each $v\in V(H)$ initial charge $\omega(v)=d(v)-26/5$. Since $\mad(H)<26/5$,
\begin{equation}\label{eq:charge}
\sum_{v\in V(H)}\omega(v)=2|E(H)|-\frac{26}{5}|V(H)|<0.
\end{equation}
A $6$-vertex with $b$ $5$-neighbors, of which $s$ are super-bad, will spend at most
\[
\frac{s}{5}+\frac{b-s}{10}=\frac{b+s}{10}\le\frac45
\]
on those neighbors, because $b\le6$ and $s\le2$ by Claim~\ref{cl:twoSuperbad}. Thus the following rules always leave a nonnegative amount to distribute to $4$-neighbors:

\begin{description}\setlength{\itemsep}{0pt}\setlength{\parsep}{0pt}
\item[(R1)] Each $6$-vertex sends $1/5$ to every adjacent super-bad $5$-vertex.
\item[(R2)] Each $6$-vertex sends $1/10$ to every adjacent bad $5$-vertex.
\item[(R3)] Each $6$-vertex sends $1/15$ to every adjacent semi-bad $5$-vertex.
\item[(R4)] Each $6$-vertex sends $1/20$ to every adjacent semi-good $5$-vertex.
\item[(R5)] Each $6$-vertex sends $1/25$ to every adjacent good $5$-vertex.
\item[(R6)] After (R1)--(R5), each $6$-vertex having $k\ge1$ $4$-neighbors distributes its entire remaining charge equally among those $k$ neighbors. If $k=0$, it retains the remaining charge.
\end{description}
Let $\omega'(v)$ be the charge after these transfers. The sum is unchanged.

\begin{claim}[Uniform contribution to a $4$-vertex]\label{cl:uniform}
Every $6$-vertex $u$ transfers at least $3/20$ to each adjacent $4$-vertex $v$ under (R1)--(R6).
\end{claim}
\begin{proof}
Let $a$ denote the number of $4$-neighbors of $u$ other than $v$, $b$ its number of $5$-neighbors, and $s$ its number of super-bad $5$-neighbors. By Claims~\ref{cl:6four} and~\ref{cl:twoSuperbad}, and the degree of $u$,
\[
0\le a\le3,\qquad 0\le b\le5-a,\qquad 0\le s\le\min\{2,b\}.
\]
Recall that $r(w)$ is the number of $6$-neighbors of a $5$-vertex $w$. The actual contribution under (R6) is
\[
c(u,v)=\frac{1}{a+1}\left(\frac45-\sum_{\substack{w\in N(u)\\d(w)=5}}\frac{1}{5r(w)}\right).
\]
The sum is at most $s/5+(b-s)/10=(b+s)/10$, so
\begin{equation}\label{eq:contribution}
c(u,v)\ge c(a,b,s):=\frac{8-b-s}{10(a+1)}.
\end{equation}
If $s=0$, then $b\le5-a$, and hence
\[
c(a,b,0)\ge\frac{a+3}{10(a+1)}\ge\frac3{20}\qquad(0\le a\le3).
\]
If $s>0$, choose a super-bad neighbor $w$. The sum of the degrees of $u$'s neighbors other than $w$ is at most
\[
4(a+1)+5(b-1)+6(5-a-b)=29-2a-b.
\]
Claim~\ref{cl:degreesum} makes this at least $25$, so $2a+b\le4$. Since $b\ge1$, this forces $a=0$, $b\le4$ or $a=1$, $b\le2$; in either case substitution in~\eqref{eq:contribution} yields $c(a,b,s)\ge1/5$. The possible cases are summarized in Table~\ref{tab:uniform}. Since $s>0$ rules out $a\ge2$, this proves $c(u,v)\ge3/20$ in all cases.
\begin{table}[htbp]\centering\small
\caption{Guaranteed transfer from a $6$-vertex to an adjacent $4$-vertex.}\label{tab:uniform}
\begin{tabular}{@{}lll@{}}\toprule
Case & Constraints & Guaranteed contribution\\\midrule
$s=0$ & $0\le a\le3,\ b\le5-a$ & $\dfrac{a+3}{10(a+1)}\ge\dfrac3{20}$\\[4pt]
$s>0,\ a=0$ & $1\le b\le4,\ s\le2$ & $\dfrac{8-b-s}{10}\ge\dfrac15$\\[4pt]
$s>0,\ a=1$ & $1\le b\le2,\ s\le2$ & $\dfrac{8-b-s}{20}\ge\dfrac15$\\\bottomrule
\end{tabular}
\end{table}
\end{proof}

\begin{claim}\label{cl:finalcharges}
Every vertex has nonnegative final charge.
\end{claim}
\begin{proof}
By Claim~\ref{cl:mindeg}, there are only three degree cases.

\emph{Case 1: $d(v)=4$.} The initial charge is $-6/5$. We divide into exactly the three neighborhood types arising from Claims~\ref{cl:44neighbors} and~\ref{cl:four}.

\emph{Subcase 1.1: a $4$-neighbor.} Let $w$ be a neighboring $4$-vertex. The other three neighbors of $v$ have degree six. Claim~\ref{cl:doublestar} shows that each of those three $6$-vertices has $v$ as its only $5^-$-neighbor. It pays nothing under (R1)--(R5) and has only one recipient under (R6), so it sends its entire $4/5$ initial charge to $v$. Thus
\[
\omega'(v)\ge-\frac65+3\cdot\frac45=\frac65>0.
\]

\emph{Subcase 1.2: one $5$-neighbor and three $6$-neighbors.} Write $N(v)=\{u_1,u_2,u_3,w\}$ with $d(u_i)=6$, $d(w)=5$. For each $i$, let $a_i$ be the number of other $4$-neighbors of $u_i$ and $b_i$ its number of $5$-neighbors. Color $H-v$ and evaluate each edge's strong conflicts in the original $H$. By the degree-sum bound for the five neighbors of $u_i$ besides $v$ and the degree sequence of the other three neighbors of $v$, we obtain
\[
|L(vu_i)|\ge45-\big[(30-2a_i-b_i)+(2\cdot5+4)\big]=1+2a_i+b_i,
\qquad |L(vw)|\ge6.
\]
If the first three lists admit an SDR, color $vu_1,vu_2,vu_3$ with distinct colors and then $vw$ from its list of at least six colors; this extends the coloring. Otherwise Hall's theorem gives a deficient subfamily of the first three lists. A deficient singleton is impossible, since each list is nonempty. A deficient pair consists of two lists of size at most one; a deficient triple consists of three lists of size at most two. Thus in either case at least two lists have size at most two. For the corresponding indices, $1+2a_i+b_i\le2$, so $a_i=0$ and $b_i\le1$. Each of the corresponding $6$-vertices has no other $4$-neighbor and spends at most $1/5$ on $5$-neighbors. It therefore transfers at least $3/5$ to $v$. Consequently
\[
\omega'(v)\ge-\frac65+2\cdot\frac35=0.
\]

\emph{Subcase 1.3: four $6$-neighbors.} Write $N(v)=\{u_1,u_2,u_3,u_4\}$ and again let $a_i$ denote the other $4$-neighbors, $b_i$ the $5$-neighbors, and $s_i$ the super-bad $5$-neighbors of $u_i$. After coloring $H-v$,
\[
|L(vu_i)|\ge45-\big[(30-2a_i-b_i)+3\cdot5\big]=2a_i+b_i=:t_i.
\]
An SDR for the four lists would extend the coloring. Otherwise choose a nonempty Hall-deficient index set $I$ of size $k$, with $\big|\bigcup_{i\in I}L(vu_i)\big|\le k-1$. Hence $t_i\le k-1$ for every $i\in I$.

For $k=2,3,4$, the restrictions $2a_i+b_i\le k-1$ leave, respectively, $a_i=0,b_i\le1$; either $a_i=0,b_i\le2$ or $a_i=1,b_i=0$; and either $a_i=0,b_i\le3$ or $a_i=1,b_i\le1$. Substitution into~\eqref{eq:contribution} gives the individual transfer bounds in Table~\ref{tab:hall}. For each $k$, the $k$ vertices in $I$ transfer at least $6/5$ in total and cover the deficit of $v$.
\begin{table}[htbp]\centering\small
\caption{Minimum transfers for Hall-deficient subfamilies.}\label{tab:hall}
\begin{tabular}{@{}ccc@{}}\toprule
$k$ & Restriction on $2a_i+b_i$ & $\min c(a_i,b_i,s_i)$\\\midrule
$2$ & $\le1$ & $3/5$\\
$3$ & $\le2$ & $2/5$\\
$4$ & $\le3$ & $3/10$\\\bottomrule
\end{tabular}
\end{table}
When $k=1$, one of the original lists is empty. Since $|L(vu_i)|\ge t_i\ge0$, it follows that $t_i=0$, i.e., $a_i=b_i=0$. This $6$-neighbor therefore has $v$ as its only $5^-$-neighbor and sends the entire $4/5$ to $v$. The other three $6$-neighbors each transfer at least $3/20$ by Claim~\ref{cl:uniform}. Hence
\[
\omega'(v)\ge-\frac65+\frac45+3\cdot\frac3{20}=\frac1{20}>0.
\]

\emph{Case 2: $d(v)=5$.} By Claim~\ref{cl:5has6}, the vertex has $r\ge1$ $6$-neighbors, with $1\le r\le5$. The rule corresponding to its type transfers $1/(5r)$ from each of those neighbors. Thus
\[
\omega'(v)=5-\frac{26}{5}+r\cdot\frac1{5r}=0.
\]

\emph{Case 3: $d(v)=6$.} The initial charge is $4/5$. As verified before the rules were stated, (R1)--(R5) spend at most $4/5$. Rule (R6) distributes only the nonnegative remainder, so $\omega'(v)\ge0$.

Since discharging conserves total charge while all final charges are nonnegative,~\eqref{eq:charge} yields
\[
0\le\sum_{v\in V(H)}\omega'(v)=\sum_{v\in V(H)}\omega(v)<0,
\]
a contradiction. This proves Theorem~\ref{thm:main}.
\end{proof}

\section*{Acknowledgements}
This work was supported by the Natural Science Foundation of Xinjiang Uygur Autonomous Region (No.~2025D01C38) and the National Natural Science Foundation of China (No.~12461066).
\section*{Declaration of competing interest}
The authors declare that they have no competing interests.

\end{document}